\documentclass[12pt,draft]{article} 
\usepackage{amsmath, amssymb, amsthm, amsfonts, indentfirst}
\usepackage{enumerate, color, bm, graphicx, here}
\usepackage{framed}
\makeatletter
\def\@cite#1#2{[{{\bfseries #1}\if@tempswa , #2\fi}]}
\renewcommand{\section}{%
\@startsection{section}{1}{\z@}
{0.5truecm plus -1ex minus -.2ex}%
{1.0ex plus .2ex}{\bfseries\large}}
\def\@seccntformat#1{\csname the#1\endcsname.\ }
\makeatother

\numberwithin{equation}{section} 
\theoremstyle{theorem}
\newtheorem{thm}{Theorem}[section]

\newtheorem{lem}[thm]{Lemma}
\newtheorem{prop}[thm]{Proposition}
\theoremstyle{definition}

\newtheorem{remark}{Remark}[section]

\newcommand{\ep}{\varepsilon}
\newcommand{\pa}{\partial}

\newcommand{\ol}{\overline}

\newcommand{\tmax}{T_{\max}}

\newcommand{\lp}[2]{\| #2 \|_{L^{#1}(\Omega)}}

\newcommand{\Ko}{K_1}
\newcommand{\Ktw}{K_2} 
\newcommand{\Kth}{K_3}
\newcommand{\Kf}{K_4}

\newcommand{\cdel}{\eta_1}
\newcommand{\cgam}{\eta_2}

\newcommand{\io}{\int_\Omega}

\begin{document}
\footnote[0]
    {2020 {\it Mathematics Subject Classification}\/. 
    Primary: 35B40; 
    Secondary: 35K45, 35Q92, 92C17.
    }
\footnote[0]
    {{\it Key words and phrases}\/: 
     Tuberculosis; chemotaxis; asymptotic behavior; stability; instability.}
\begin{center}
\Large{{\bf 
Stability vs.\ instability of an infection-free equilibrium in a model for \\ tuberculosis granuloma formation}}
\end{center}
\vspace{5pt}
\begin{center}
    Masaaki Mizukami
    \\
               \vspace{8pt}
    Department of Mathematics, Faculty of Education, Kyoto University of Education\\
    1, Fujinomori, Fukakusa, Fushimi-ku, Kyoto, 612-8522, Japan\\
               \vspace{15pt}
    Yuya Tanaka
    \footnote{Corresponding author.}\\
               \vspace{8pt}
    Department of Mathematical Sciences,
    Kwansei Gakuin University\\
    1, Uegahara, Gakuen, Sanda, Hyogo, 669-1330, Japan\\ 
        \footnote[0]{{E-mail addresses}:
    {\tt masaaki.mizukami.math@gmail.com},
    {\tt yuya.tns.6308@gmail.com}}
               \vspace{15pt}
\end{center}
\begin{center}    
    \small \today
\end{center}

\vspace{2pt}
\newenvironment{summary}
{\vspace{.5\baselineskip}\begin{list}{}{%
     \setlength{\baselineskip}{0.85\baselineskip}
     \setlength{\topsep}{0pt}
     \setlength{\leftmargin}{12mm}
     \setlength{\rightmargin}{12mm}
     \setlength{\listparindent}{0mm}
     \setlength{\itemindent}{\listparindent}
     \setlength{\parsep}{0pt}
     \item\relax}}{\end{list}\vspace{.5\baselineskip}}
\begin{summary}
{\footnotesize {\bf Abstract.} 
This paper deals with a problem which describes tuberculosis granuloma formation
  \begin{align*}
  \begin{cases}
    u_t = D_u \Delta u - \chi_u \nabla \cdot (u \nabla v) 
            - \gamma_u uv - \delta_u u + \beta_u,
    &x \in \Omega,\ t>0, \\
    v_t = D_v \Delta v + \rho_v v -\gamma_v uv + \mu_v w,
    &x \in \Omega,\ t>0, \\
    w_t = D_w \Delta w + \gamma_w uv - \alpha_w wz - \mu_w w,
    &x \in \Omega,\ t>0, \\
    z_t = D_z \Delta z - \chi_z \nabla \cdot (z \nabla w)
            + \alpha_z f(w)z - \delta_z z,
    &x \in \Omega,\ t>0
  \end{cases}
  \end{align*}
under homogeneous Neumann boundary conditions and initial conditions, where $\Omega \subset \mathbb{R}^n$ ($n\ge 2$)
is a smooth bounded domain. 
The first result is asymptotic stability of 
the infection-free equilibrium 
$E_0:=(\beta_u/\delta_u,0,0,0)$ when 
$R_0 := \frac{\mu_v \gamma_w}{\mu_w \gamma_v } + \frac{\delta_u \rho_v}{\beta_u \gamma_v} < 1$;
if $R_0<1$ and 
initial data are small in some sense, then the solution $(u,v,w,z)$ of the problem exists globally and converges to $E_0$
exponentially. 
The second is a partial result on instability of $E_0$ when $R_0\ge1$ in two-/three-dimensions; 
more precisely, it is shown that 
$\int_\Omega v \ge C e^{\big( \rho_v -\frac{\beta_u}{\delta_u} \gamma_v \big)t }$ 
with some $C>0$ when
$\frac{\delta_u \rho_v}{\beta_u \gamma_v}\ge1$.}
\end{summary}
\vspace{10pt}

\newpage

%
%
\section{Introduction}
This paper presents a continuation of our previous study \cite{MT2}
which deals with the model for tuberculosis granuloma formation:
  \begin{align}\label{P}
  \begin{cases}
    u_t = D_u \Delta u - \chi_u \nabla \cdot (u \nabla v) 
            - \gamma_u uv - \delta_u u + \beta_u,
    &x \in \Omega,\ t>0, \\
    v_t = D_v \Delta v + \rho_v v -\gamma_v uv + \mu_v w,
    &x \in \Omega,\ t>0, \\
    w_t = D_w \Delta w + \gamma_w uv - \alpha_w wz - \mu_w w,
    &x \in \Omega,\ t>0, \\
    z_t = D_z \Delta z - \chi_z \nabla \cdot (z \nabla w)
            + \alpha_z f(w)z - \delta_z z,
    &x \in \Omega,\ t>0, \\
    \nabla u \cdot \nu 
    = \nabla v \cdot \nu 
    = \nabla w \cdot \nu
    = \nabla z \cdot \nu
    = 0,
    &x \in \partial \Omega,\ t>0, \\
    u(\cdot,0) = u_0, 
    \quad
    v(\cdot,0) = v_0, 
    \quad
    w(\cdot,0) = w_0,
    \quad
    z(\cdot,0) = z_0,
    &x \in \Omega, 
  \end{cases}
  \end{align}
where $\Omega \subset \mathbb{R}^n$ ($n \ge 2$) 
is a bounded domain with smooth boundary $\partial\Omega$, 
$\nu$ is the outward normal vector to $\pa\Omega$, 
\begin{align}\label{condi;constants}
D_u, D_v, D_w, D_z, \chi_u,\chi_z,\gamma_u,\gamma_v,\gamma_w, \mu_v,\mu_w,\alpha_w,\alpha_z,\delta_u,\delta_z,\rho_v,\beta_u>0,
\end{align}
and $u_0, v_0, w_0, z_0 \geq 0$ in $\Omega$ as well as $f$ satisfies
  \begin{align}\label{f}
    f \in C^1(\mathbb{R}),
    \qquad 
    0 \le f(s) \le s
    \quad\mbox{for all $s\in(0,\infty)$}. 
  \end{align}
Here, unknown functions $u,v,w,z$ describe the densities
of healthy macrophages, bacteria, infected macrophages, CD4 T cells, respectively.
This model was introduced by Feng \cite{Feng2024} as a mathematical model of the evolution of granuloma based on a Keller--Segel system (\cite{KS1,KS2}; for more details see the surveys \cite{Arumugam-Tyagi, B-B-T-W, LW_Survey}). 
For further explanation of the model and the history of 
its modeling, see \cite{Feng2024,FLM3}. 

\medskip 

\noindent\textbf{Previous works and main results.} 
Feng \cite{Feng2024} considered the corresponding ODE system of \eqref{P} with $\gamma_u=\gamma_w$ and $f(w)=\frac{w}{1+w}$ and first derived the basic reproduction number
  \begin{align*}
    R_0:= \frac{\beta_u \mu_v \gamma_w + \delta_u \rho_v \mu_w}{\beta_u \gamma_v \mu_w}
    = \frac{\mu_v \gamma_w}{\mu_w \gamma_v } + \frac{\delta_u \rho_v}{\beta_u \gamma_v},
  \end{align*}
which plays a crucial role in the analysis of boundary equilibria.
Indeed, it was shown that the infection-free equilibrium 
$E_0:=(\beta_u/\delta_u,0,0,0)$ is locally 
asymptotically stable when $R_0<1$,
whereas $E_0$ is unstable when $R_0>1$.
Also a result on existence and stability of an immune-free equilibrium $E_1:=(u^*,v^*,w^*,0)$ was established when $R_0<1$ with additional conditions. 
Moreover, Feng \cite{Feng2024} proved existence of positive equilibria in the ODE system, and performed numerical simulations of both the ODE system and the PDE system in one-/two-dimensional setting.

The mathematical results for the original problem \eqref{P} 
have been established in \cite{FLM3,MT2}.
Precisely, in \cite{FLM3} global existence was proved for classical solutions in two dimensions and for weak solutions in three dimensions 
(see also \cite{ZZ_2026_ZAMP} for a related result 
on global classical solvability in the model with gradient-dependent flux limitation for $n\le3$). 
After that, the authors in \cite{MT2} considered the model \eqref{P} in the spacial case
    \begin{align}\label{spacial}
    D_u=D_v=D_w=D_z=\chi_u=\chi_z=\gamma_u=\gamma_v=\gamma_w= \mu_w=\alpha_w=\alpha_z=\delta_u=\delta_z=\rho_v=1
    \end{align}
and showed the following result on global existence of classical solutions and asymptotic stability of $E_0=(\beta_u,0,0,0)$ in two and higher dimensions:




\begin{prop}[\cite{MT2}]\label{prop;MT2}
    Let $\Omega \subset \mathbb{R}^n$ $(n\ge2)$ be a smooth bounded domain and $q>n$. Suppose \eqref{f}, $\beta_u,\mu_v>0$ and \eqref{spacial}
    as well as 
    \[
        R_0 = \mu_v + \frac{1}{\beta_u} < 1.
    \]
    Then for all $\alpha>0$ and $\xi \in \big(\mu_v,1-\frac{1}{\beta_u}\big)$ 
    there exist $\eta, \ep_0, C>0$
    with the following property\/{\rm :}
    Whenever the initial data satisfies that
    $(u_0,v_0,w_0,z_0) \in  
    C^0(\ol{\Omega}) \times W^{1,q}(\Omega) \times W^{1,q}(\Omega) \times C^0(\ol{\Omega})$
    is nonnegative and 
    \[
    \|u_0 - \beta_u\|_{L^\infty(\Omega)} =\alpha,
    \quad
    \lp{\infty}{v_0+\xi w_0} \le \ep_0,
    \quad\mbox{and}\quad
    \lp{q}{\nabla v_0} \le \sqrt{\ep_0},
    \]
    there exists a unique global classical solution of \eqref{P} which fulfills
    \[
    \|u(\cdot,t) - \beta_u\|_{L^\infty(\Omega)}
    + \| v(\cdot,t) \|_{W^{1,q}(\Omega)}
    + \| w(\cdot,t) \|_{W^{1,q}(\Omega)}
    + \| z(\cdot,t) \|_{L^\infty(\Omega)}
    \le C e^{-\eta t}
    \]
    for all $t\in(0,\infty)$.
\end{prop}

As mentioned above, this result is restricted to a special case, and a corresponding stability result under \eqref{condi;constants} remains open.
In the present paper we first establish asymptotic stability of 
$E_0=(\beta_u/\delta_u,0,0,0)$ in the general case when $R_0<1$. 
The first main result reads as follows.

\begin{thm}\label{thm;sta}
    Let $\Omega \subset \mathbb{R}^n$ $(n\ge2)$ be a smooth bounded domain and $q>n$. Suppose \eqref{condi;constants} and \eqref{f} as well as 
  \begin{align}\label{rep:sta}
    R_0 = \frac{\mu_v \gamma_w}{\mu_w \gamma_v } + \frac{\delta_u \rho_v}{\beta_u \gamma_v} < 1.
  \end{align}
Then for all $\alpha>0$ 
there exist $\eta_*, \ep_0, C>0$
with the following property\/{\rm :}
Whenever the initial data satisfies that 
\begin{align}\label{condi;n=2;initial}
  (u_0,v_0,w_0,z_0) \in  
    C^0(\ol{\Omega}) \times W^{1,q}(\Omega) \times W^{1,q}(\Omega) \times C^0(\ol{\Omega}) 
 \quad\mbox{is nonnegative}
\end{align}
and 
  \[
    \left\|u_0 - \frac{\beta_u}{\delta_u}\right\|_{L^\infty(\Omega)} =\alpha,
    \quad
    \lp{q}{v_0} \le \ep_0,
    \quad
    \lp{q}{\nabla v_0} \le \sqrt{\ep_0}
    \quad\mbox{and}\quad
    \lp{\infty}{w_0}\le\ep_0,
  \]
there exists a unique global classical solution of \eqref{P} which fulfills
  \[
    \left\|u(\cdot,t) - \frac{\beta_u}{\delta_u}\right\|_{L^\infty(\Omega)}
    + \| v(\cdot,t) \|_{W^{1,q}(\Omega)}
    + \| w(\cdot,t) \|_{W^{1,q}(\Omega)}
    + \| z(\cdot,t) \|_{L^\infty(\Omega)}
    \le C e^{-\eta_* t}
  \]
for all $t\in(0,\infty)$.
\end{thm}

\begin{remark}
    Theorem \ref{thm;sta} not only gives asymptotic stability of $E_0$ in the general case but also improves the smallness condition on $\lp{\infty}{v_0}$ in Proposition \ref{prop;MT2} to that on $\lp{q}{v_0}$.
\end{remark}

From the above result, a natural question arises: 
\begin{center}
    {\it Is the infection-free equilibrium $E_0=(\beta_u/\delta_u,0,0,0)$ unstable when $R_0\ge1$?} 
\end{center}
We next give partial answers to this question for \eqref{P}. 
The first shows instability of $E_0$ in a classical sense in two dimensions. 
The second is a corresponding result in a weak sense in three dimensions.

\begin{thm}\label{thm;insta;n=2}
  Let $\Omega \subset \mathbb{R}^2$ be a smooth bounded domain, suppose \eqref{condi;constants} and \eqref{f}, and assume \eqref{condi;n=2;initial} with some $q>2$ and $\log{v_0} \in L^1(\Omega)$. Then there exists a unique global classical solution of \eqref{P} and one can find $C>0$ such that 
\[
 \io v(\cdot,t) \ge
  C e^{\left( \rho_v -\frac{\beta_u}{\delta_u} \gamma_v \right)t }
\]
for all $t>0$. Moreover, 
the following holds\/{\rm :} 
\begin{enumerate}
  \item If $\delta_u \rho_v - \beta_u \gamma_v >0$, 
  then $\lp{\infty}{v(\cdot,t)}\to \infty$ as $t\to \infty$. 
  \item If $\delta_u \rho_v - \beta_u \gamma_v = 0$, 
  then $\lp{\infty}{v(\cdot,t)}\not\to 0$ as $t\to \infty$. 
\end{enumerate}
\end{thm}

\begin{thm}\label{thm;insta;n=3}
  Let $\Omega \subset \mathbb{R}^3$ be a smooth bounded domain, suppose \eqref{condi;constants} and \eqref{f} and let 
\begin{align}\label{condi;n=3;initial;1}
(u_0,v_0,w_0,z_0) \in  
    L\log L(\Omega) \times L^\infty(\Omega) \times L^\infty(\Omega) \times L\log L(\Omega)
\end{align}
be nonnegative such that 
\begin{align}\label{condi;n=3;initial;2}
  (\sqrt{v_0},\sqrt{w_0}) \in (W^{1,2}(\Omega))^2,\quad 
\log v_0 \in L^1(\Omega). 
\end{align}
Then there exists at least one weak solution of \eqref{P} 
(in the sense of \cite[Definition 5.5]{FLM3})
and one can find $C>0$ such that 
\[
   \io v(\cdot,t) \ge 
  C e^{\left( \rho_v -\frac{\beta_u}{\delta_u} \gamma_v \right)t }
\]
for a.a.\ $t>0$. Moreover, there is a set of measure zero $\mathcal{N}$ which satisfies the following\/{\rm :} 
\begin{enumerate}
  \item If $\delta_u \rho_v - \beta_u \gamma_v >0$, 
  then $\lp{\infty}{v(\cdot,t)}\to \infty$ as $(0,\infty)\setminus \mathcal{N} \ni t \to \infty$. 
  \item If $\delta_u \rho_v - \beta_u \gamma_v = 0$, 
  then $\lp{\infty}{v(\cdot,t)}\not\to 0$ as $(0,\infty)\setminus \mathcal{N} \ni t \to \infty$. 
\end{enumerate}
\end{thm}

\begin{remark}
    The condition $R_0=\frac{\mu_v \gamma_w}{\mu_w \gamma_v } + \frac{\delta_u \rho_v}{\beta_u \gamma_v}\ge1$ is equivalent to the following conditions:
    \begin{enumerate}
        \item[(i)] $\dfrac{\delta_u \rho_v}{\beta_u \gamma_v}\ge1$ and $\dfrac{\mu_v \gamma_w}{\mu_w \gamma_v }>0$, 
        \item[(ii)] $\dfrac{\delta_u \rho_v}{\beta_u \gamma_v} <1$ and $\dfrac{\mu_v \gamma_w}{\mu_w \gamma_v }\ge1-\dfrac{\delta_u \rho_v}{\beta_u \gamma_v}$.
    \end{enumerate}
    Theorems \ref{thm;insta;n=2} and \ref{thm;insta;n=3} deal with only the case (i).
\end{remark}

\noindent\textbf{Main ideas and plan of the paper.} 
In Section \ref{sec:sta} we prove Theorem \ref{thm;sta}. 
Before explaining the idea of the proof, 
let us briefly recall the approach in the previous study \cite{MT2}. 
We formally assume that $u \approx \beta_u$,
and add the second and third equations in \eqref{P} 
(with $D_v=D_w=\rho_v=\gamma_v=\gamma_w=\alpha_w=\mu_w=1$) 
to obtain
\[
    (v+\xi w)_t \approx \Delta (v+\xi w) - ((1-\xi)\beta_u-1)v -(\xi-\mu_v)w-\xi wz,
\]
where $\xi>0$ is a constant. 
When $R_0=\mu_v+1/\beta_u<1$, we can choose $\xi \in (\mu_v,1-1/\beta_u)$,
which implies that $(1-\xi)\beta_u-1 >0$ and $\xi-\mu_v>0$.  
We thus find $\eta>0$ such that
\[
    (v+\xi w)_t \lesssim \Delta (v+\xi w) - \eta(v+\xi w).
\]
By a comparison principle we can derive
\[
    \lp{\infty}{v(\cdot,t)+\xi w(\cdot,t)} \lesssim \lp{\infty}{v_0+\xi w_0} e^{-\eta t}.
\]
This estimate is one of the keys to the proof of asymptotic stability of $E_0$, 
but the above approach is not applicable when $D_v\neq D_w$.

To overcome this difficulty, we will consider an evolution of the total mass functional $\io (v+\xi w)$. 
Then we no longer need to be careful about the diffusion terms, and 
similarly as above we obtain $\eta_*>0$ such that
\[
    \frac{d}{dt}\int_\Omega (v+\xi w)
    \lesssim -\eta_* \int_\Omega (v+\xi w),
\]
which yields a decay estimate for $v+\xi w$ in $L^1(\Omega)$ (Lemma \ref{L1decay}):
\[
    \lp{1}{v(\cdot,t)+\xi w(\cdot,t)} \lesssim \lp{1}{v_0+\xi w_0} e^{-\eta_* t}.
\]
After that, a combination of $L^q$ energy estimates for $v$ and $w$ with 
the Gagliardo--Nirenberg inequality improves the decay estimate from $L^1(\Omega)$ to $L^q(\Omega)$ (Lemma \ref{Lpesti:vw}). 
Moreover, by the semigroup estimates we can obtain $L^\infty(\Omega)$ decay estimates for $v$ and $w$.
The rest of the proof is similar to that in \cite[Section 4]{MT2}.

\medskip

Section \ref{sec:insta} is devoted to instability analysis.
Regarding the proofs of Theorems \ref{thm;insta;n=2} and \ref{thm;insta;n=3}, 
we will take advantage of the linear growth term $+ \rho_v v$. 
Indeed, from the second equation in \eqref{P} we can obtain 
\[
    \int_\Omega \log{v(\cdot,t)} \ge \rho_v |\Omega|t - \gamma_v \int^t_0 \int_\Omega u(\cdot,t) + \int_\Omega \log{v_0}, 
\]
where the first term on the right side is derived from the term $+\rho_v v$.
Moreover, we integrate the first equation in \eqref{P} to see that for large times,
\[
    \int_\Omega u(\cdot,t) \lesssim \frac{\beta_u}{\delta_u} |\Omega|.
\]
A combination of the two estimates yields
\[
    \int_\Omega \log{v(\cdot,t)} \gtrsim \left(\rho_v - \frac{\beta_u}{\delta_u}\gamma_v \right) |\Omega|t + \int_\Omega \log{v_0}, 
\]
which together with the Jensen inequality provides exponential growth of $\int_\Omega v$.

%
%
\section{Preliminaries}

To begin with, let us state a result on local existence of classical solutions to \eqref{P}, which is given in \cite[Lemma 3.1]{FLM3}.

\begin{lem}\label{local:P}
Let $\Omega \subset \mathbb{R}^n$ $(n\ge2)$ 
be a smooth, bounded domain and assume \eqref{condi;constants}. 
Suppose \eqref{f} and \eqref{condi;n=2;initial} with some $q>n$.  
Then there exist $\tmax \in(0,\infty]$ and a uniquely determined solution
  \[
    (u,v,w,z)\in C^0([0,\tmax);C^0(\ol{\Omega}) \times W^{1,q}(\Omega) \times W^{1,q}(\Omega) \times C^0(\ol{\Omega}))
    \cap \big( C^{2,1}(\ol{\Omega}\times(0,\tmax)) \big)^4
  \]
of \eqref{P} which is nonnegative and has the property that 
  \begin{align}\label{criterion1}
    \mbox{if $\tmax<\infty$}, \quad\mbox{then}\quad
    \limsup_{t\nearrow\tmax}\left( \|u(\cdot,t)\|_{L^\infty(\Omega)} + \|z(\cdot,t)\|_{L^\infty(\Omega)} \right) = \infty.
  \end{align}
\end{lem}

We next give $L^1(\Omega)$ bounds for $u,w$ and $z$.

\begin{lem}\label{mass}
Let $\Omega \subset \mathbb{R}^n$ $(n\ge2)$
be a smooth, bounded domain and 
assume \eqref{condi;constants}.
Suppose \eqref{f} and \eqref{condi;n=2;initial} with some $q>n$. 
Then there exists $C>0$ such that
  \[
    \left\| \frac{\gamma_w}{\gamma_u}u+w+\frac{\alpha_w}{\alpha_z}z \right\|_{L^1(\Omega)}
    \le \left\| \frac{\gamma_w}{\gamma_u}u_0+w_0+\frac{\alpha_w}{\alpha_z}z_0 \right\|_{L^1(\Omega)} + C
    \quad\mbox{on $[0,\tmax)$}.
  \]
\end{lem}

\begin{proof}
From the first, third and fourth equations in \eqref{P}
and the relation \eqref{f},
we have
  \[
    \frac{d}{dt} \int_\Omega \left(\frac{\gamma_w}{\gamma_u}u+w+\frac{\alpha_w}{\alpha_z}z\right)
    \le - \min\{\delta_u,\mu_w,\delta_z\}\int_\Omega \left(\frac{\gamma_w}{\gamma_u}u+w+\frac{\alpha_w}{\alpha_z}z\right) + \frac{\beta_u \gamma_w|\Omega|}{\gamma_u}
  \]
on $(0,\tmax)$, which leads to the conclusion of this lemma.
\end{proof}

Finally we recall $L^p$-$L^q$ estimates for the 
Neumann heat semigroup (see \cite[Lemma 1.3]{W_2010} and \cite[Lemma 2.1]{CL_2016}). 

\begin{lem}\label{semi}
Let $(e^{t\Delta})_{t\ge0}$ be the Neumann heat semigroup 
in $\Omega$, and let $\lambda>0$ denote the 
first nonzero eigenvalue of $-\Delta$ in $\Omega$
under Neumann boundary condition.
Then there are $\Ko,\Ktw,\Kth,\Kf >0$ which only depend on $\Omega$ and which have the following properties\/{\rm :} 
\begin{enumerate}
  \item If $1\le q\le p \le \infty$, then 
  \[  
    \lp{p}{e^{t\Delta} \phi} \le 
        \Ko (1+ t^{-\frac n2 (\frac 1q - \frac 1p)}) e^{-\lambda t}\lp{q}{\phi} 
    \quad 
    \mbox{for all} \ t>0 
  \]
  holds for all $\phi\in L^q (\Omega)$ with $\int_\Omega \phi = 0$. 
  \item  If $1\le q\le p \le \infty$, then 
  \[
    \lp{p}{\nabla e^{t\Delta} \phi} \le 
      \Ktw (1+ t^{-\frac 12 -\frac n2 (\frac 1q - \frac 1p)}) e^{-\lambda t}\lp{q}{\phi} 
    \quad 
    \mbox{for all} \ t>0 
  \]
  holds for all $\phi\in L^q (\Omega)$. 
  \item If $2\le q\le p \le \infty$, then 
  \[
    \lp{p}{\nabla e^{t\Delta} \phi} \le 
      \Kth (1+ t^{-\frac n2 (\frac 1q - \frac 1p)}) e^{-\lambda t}\lp{q}{\nabla \phi} 
    \quad 
    \mbox{for all} \ t>0 
  \]
  holds for all $\phi\in W^{1,q} (\Omega)$. 
  \item If $1 <  q \le p \le \infty$, then 
  \[
    \lp{p}{e^{t\Delta} \nabla \cdot \varphi} \le 
      \Kf (1+ t^{-\frac 12 -\frac n2 (\frac 1q - \frac 1p)}) e^{-\lambda t}\lp{q}{\varphi} 
    \quad 
    \mbox{for all} \ t>0 
  \]
  holds for all $\varphi\in (W^{1,q} (\Omega))^n$ 
  with $\varphi \cdot \nu = 0$ on $\partial \Omega$.
\end{enumerate}
\end{lem}

%
%
\section{Stability of the infection-free equilibrium}\label{sec:sta}

We will show global existence of solutions to \eqref{P} and stability of $(\beta_u/\delta_u,0,0,0)$ when $R_0<1$.
Throughout this section, we let $q>n$, $\alpha>0$ and suppose \eqref{condi;constants}, \eqref{f} and \eqref{rep:sta}. 
Moreover, without further mention, we assume \eqref{condi;n=2;initial} with $\alpha=\lp{\infty}{u_0-\beta_u/\delta_u}$. 
Also $(u,v,w,z)$ denotes the corresponding local classical solution of \eqref{P}, 
which is given by Lemma \ref{local:P}.

\subsection{Decay estimates for $u,v,w$ when $R_0<1$}

As in \cite{MT2} let us introduce a time interval $[0,T]$ on which $\lp{\infty}{u-\beta_u/\delta_u}$ is estimated by a suitable decay function.
Noting from \eqref{rep:sta} that 
$\frac{\mu_v}{\mu_w} < \frac{\gamma_v}{\gamma_w}-\frac{\delta_u \rho_v}{\beta_u \gamma_w}$,
we take $\xi,\cdel,\cgam>0$ such that
  \begin{align}\label{constants}
    \begin{cases}
    \xi \in \big( \frac{\mu_v}{\mu_w}, \frac{\gamma_v}{\gamma_w}-\frac{\delta_u \rho_v}{\beta_u \gamma_w} \big),
    \\ 
    \cdel < \frac{\beta_u}{\delta_u}(\gamma_v-\gamma_w \xi)-\rho_v,
    \\ 
    \cgam < \min\big\{ \cdel, \delta_u,\mu_w - \frac{\mu_v}{\xi}, \lambda D_v, \delta_z \big\},
    \end{cases}    
  \end{align}
where $\lambda>0$ is given by Lemma \ref{semi}. We define $T>0$ as 
  \begin{align}\label{T}
    T := 
    \sup 
    \left\{ \tau \in (0,\tmax) \ ;\ 
      \left\| u(\cdot,t) - \frac{\beta_u}{\delta_u} \right\|_{L^\infty(\Omega)} 
      \le g(t)  
      \quad \mbox{for all $t \in [0,\tau)$}
    \right\}, 
  \end{align}
where 
  \[
    g(t):=\alpha e^{-\delta_u t} + L \|\nabla v_0\|_{L^q(\Omega)} e^{- \cgam t} + e^{-\cgam t}
    \quad\mbox{for $t\in[0,\infty)$}
  \]
with $L>0$ which will be fixed later. 

One of the keys to the proof of Theorem \ref{thm;sta} 
is to establish decay estimates for $\lp{\infty}{v}$ and $\lp{\infty}{w}$.
In the previous paper \cite{MT2}, these estimates were obtained
by using a parabolic equation for $v+\xi w$, 
which could be constructed due to $D_v=D_w=1$ 
(for details see \cite[Lemma 3.1]{MT2}).
However, the present paper deals with the general case $D_v,D_w>0$ 
(not necessarily $D_v=D_w$), and we thus cannot follow the same procedure 
as in the previous paper.
To overcome this difficulty, we first derive an $L^1$ decay estimate for $v+\xi w$. 

\begin{lem}\label{L1decay}
  Let $\xi,\cdel,\cgam>0$ satisfy \eqref{constants}. Assume that $\lp{q}{\nabla v_0}\le1$. Then,
    \begin{align}\label{L1esti}
      \lp{1}{v(\cdot,t)+\xi w(\cdot,t)} 
      \le \lp{1}{v_0+\xi w_0}e^{(\rho_v+\cgam)T_0}e^{-\cgam t}
      \quad\mbox{for all $t\in[0,T)$,}
    \end{align}
  where
    \begin{align}\label{T_0}
      T_0:=
      \begin{cases}
      0 &\mbox{if $\alpha+L+1 \le \frac{\beta_u}{\delta_u}-\frac{\rho_v+\cdel}{\gamma_v-\xi\gamma_w}$,}\\
      \frac{1}{\cgam} \log{\frac{\alpha+L+1}{\frac{\beta_u}{\delta_u}-\frac{\rho_v+\cdel}{\gamma_v-\xi\gamma_w}}} &\mbox{if $\alpha+L+1 > \frac{\beta_u}{\delta_u}-\frac{\rho_v+\cdel}{\gamma_v-\xi\gamma_w}$.}
      \end{cases}
    \end{align}
\end{lem}
\begin{proof}
From the second and third equations in \eqref{P} we see that 
\begin{align}\label{v+xiw}
  \frac{d}{dt} \int_\Omega(v+\xi w)
  &= \rho_v \int_\Omega v - \gamma_v \int_\Omega uv + \mu_v \int_\Omega w
    + \xi \left(\gamma_w \int_\Omega uv - \alpha_w \int_\Omega wz - \mu_w \int_\Omega w\right)
  \notag\\
  &= \rho_v \int_\Omega v - (\gamma_v - \xi\gamma_w) \int_\Omega uv - (\xi \mu_w - \mu_v) \int_\Omega w
    - \xi \alpha_w \int_\Omega wz
\end{align}
on $(0,\tmax)$. 
Since $\xi \in \big( \frac{\mu_v}{\mu_w}, \frac{\gamma_v}{\gamma_w}-\frac{\delta_u \rho_v}{\beta_u \gamma_w} \big)$, we have $\gamma_v-\xi\gamma_w>0$ and $\xi\mu_w- \mu_v>0$. 
Thus we can drop the last three integrals in \eqref{v+xiw} and add the integral $+ \rho_v \xi \int_\Omega w$ to obtain
  \[
  \frac{d}{dt} \int_\Omega(v+\xi w)
  \le \rho_v \int_\Omega (v+\xi w) 
  \quad\mbox{on $(0,\tmax)$,}
  \]
which yields 
  \begin{align}\label{v+xiw:2}
  \lp{1}{v(\cdot,t)+\xi w(\cdot,t)} \le \lp{1}{v_0+\xi w_0}e^{\rho_v t}
  \quad\mbox{on $[0,\tmax)$.}
  \end{align}
This together with the inequality $e^{\rho_v t} \le e^{(\rho_v+\cgam)T_0}e^{-\cgam t}$ for $t\in[0,T)\cap[0,T_0)$ implies that
  \[
  \lp{1}{v(\cdot,t)+\xi w(\cdot,t)}
  \le \lp{1}{v_0+\xi w_0}e^{(\rho_v+\cgam)T_0}e^{-\cgam t}
  \quad\mbox{for all $t\in[0,T)\cap[0,T_0)$.}
  \]
The conclusion \eqref{L1esti} is directly derived if $T_0 \ge T$.
We thus consider the case $T_0<T$.
The third condition in \eqref{constants} and the assumption $\lp{q}{\nabla v_0}\le1$ as well as \eqref{T_0} lead to the inequality
  \[
  g(t) \le (\alpha+L+1) e^{-\cgam t} \le (\alpha+L+1) e^{-\cgam T_0} \le \frac{\beta_u}{\delta_u}-\frac{\rho_v+\cdel}{\gamma_v-\xi\gamma_w}
  \quad\mbox{for all $t\in[T_0,T)$}.
  \]
Hence we infer from \eqref{T} that $\| u(\cdot,t) - \beta_u/\delta_u \|_{L^\infty(\Omega)} \le g(t) \le \beta_u/\delta_u- (\rho_v+\cdel)/(\gamma_v-\xi\gamma_w)$ for all $t \in [T_0,T)$, 
which entails that
  \[
    u \ge \frac{\rho_v+\cdel}{\gamma_v-\xi\gamma_w} 
    \quad\mbox{on $\Omega\times[T_0,T)$.}
  \]
Applying this inequality to \eqref{v+xiw} and recalling the relation $\cgam<\min\big\{\cdel,\mu_w-\frac{\mu_v}{\xi}\big\}$ in \eqref{constants}, we infer that
  \[
  \frac{d}{dt} \int_\Omega(v+\xi w)
  \le -\cdel \int_\Omega v - \xi \left(\mu_w - \frac{\mu_v}{\xi}\right) \int_\Omega w
  \le -\cgam \int_\Omega (v +\xi w)
  \quad\mbox{for all $t\in[T_0,T)$.}
  \]
This differential inequality gives us that 
  \[
  \lp{1}{v(\cdot,t)+\xi w(\cdot,t)}
  \le \lp{1}{v(\cdot,T_0)+\xi w(\cdot,T_0)}e^{-\cgam (t-T_0)}
  \quad\mbox{for all $t\in[T_0,T)$.}
  \]
A combination of this inequality and \eqref{v+xiw:2} with $t=T_0$ yields \eqref{L1esti} on $[T_0,T)$. 
\end{proof}

Thanks to Lemma \ref{L1decay} and by using a combination of $L^q$ energy estimates for $v$ and $w$, we can establish the following $L^q$ decay estimate.

\begin{lem}\label{Lpesti:vw}
    Let $\xi,\cdel,\cgam>0$ satisfy \eqref{constants}. 
    Moreover, assume that $\lp{q}{\nabla v_0}\le1$. Then there exists $C>0$ such that
    \[
    \lp{q}{v(\cdot,t)}^q+\lp{q}{w(\cdot,t)}^q
    \le C \left( \lp{q}{v_0}^q + \lp{q}{w_0}^q + \lp{1}{v_0+\xi w_0}^q \right)e^{-q\cgam t}
    \]
    for all $t\in[0,T)$.
\end{lem}
\begin{proof}
    Multiplying the second equation in \eqref{P} by $qv^{q-1}$ and integrating over $\Omega$, 
    we have
    \[
    \frac{d}{dt} \io v^q 
    = - \frac{4(q-1)D_v}{q} \io |\nabla v^\frac{q}{2}|^2
      + q\rho_v \io v^q - q\gamma_v \io uv^q + q\mu_v \io v^{q-1}w
    \]
    on $(0,\tmax)$. Dropping the third integral on the right side and using the Young inequality implies that 
    \[
    \frac{d}{dt} \io v^q 
    \le - \frac{4(q-1)D_v}{q} \io |\nabla v^\frac{q}{2}|^2
        + [q\rho_v + (q-1)\mu_v + q\mu_w] \io v^q 
        + \mu_v \io w^q 
        - q\mu_w \io v^q
    \]
    on $(0,\tmax)$. 
    Noting from \eqref{T} that 
    $u \le \alpha + L + 1 + \frac{\beta_u}{\delta_u}=:c_1$ on $\Omega \times (0,T)$,
    we similarly see that
    \begin{align*}
    \frac{d}{dt} \io w^q
    &= - \frac{4(q-1)D_w}{q} \io |\nabla w^\frac{q}{2}|^2
       + q\gamma_w \io uvw^{q-1} - q\alpha_w \io w^q z - q\mu_w \io w^q
    \\
    &\le - \frac{4(q-1)D_w}{q} \io |\nabla w^\frac{q}{2}|^2
         + \gamma_wc_1 \io v^q + (q-1)\gamma_wc_1 \io w^q - q\mu_w \io w^q
    \end{align*}
    on $(0,T)$.
    Thus it follows that
    \begin{align}\label{dt:vpwp}
    \frac{d}{dt} \io (v^q+w^q)
    &\le - \frac{4(q-1)D_v}{q} \io |\nabla v^\frac{q}{2}|^2
         + c_2 \io v^q 
         - \frac{4(q-1)D_w}{q} \io |\nabla w^\frac{q}{2}|^2
         + c_3 \io w^q
    \notag\\&\quad\,
         - q\mu_w \io (v^q+w^q)
    \end{align}
    on $(0,T)$, where $c_2:=q\rho_v + (q-1)\mu_v + q\mu_w + \gamma_w c_1$ and $c_3:=\mu_v + (q-1)\gamma_wc_1$.
    We next invoke the Gagliardo--Nirenberg inequality and the Young inequality to find
    $c_4,c_5,c_6>0$ such that
    \begin{align*}
    \lp{2}{v^\frac{q}{2}}^2
    &\le c_4\lp{2}{\nabla v^\frac{q}{2}}^{2\theta} \lp{\frac2q}{v^\frac{q}{2}}^{2(1-\theta)}+c_4\lp{\frac2q}{v^\frac{q}{2}}^2
    \\
    &\le \frac{4(q-1)D_v}{qc_2}\lp{2}{\nabla v^\frac{q}{2}}^2 + c_5 \lp{1}{v}^q
    \end{align*}
    and 
    \[
    \lp{2}{w^\frac{q}{2}}^2
    \le \frac{4(q-1)D_w}{qc_3}\lp{2}{\nabla w^\frac{q}{2}}^2 + c_6 \lp{1}{w}^q,
    \]
    where $\theta:=\big(\frac{q}{2}-\frac{1}{2}\big)/\big(\frac{q}{2}-\frac12+\frac{1}{n}\big)\in(0,1)$. 
    A combination of these two inequalities and \eqref{dt:vpwp} entails that 
    \begin{align}\label{dt:vpwp-2}
    \frac{d}{dt} \io (v^q+w^q)
    &\le - q\mu_w \io (v^q+w^q)
         + c_2c_5 \left(\io v\right)^q
         + c_3c_6 \left(\io w\right)^q
    \notag\\
    &\le - q\mu_w \io (v^q+w^q)
         + c_7 \left[\io (v+\xi w)\right]^q
    \quad\mbox{on $(0,T)$,}
    \end{align}
    where $c_7:=\max\{c_2c_5,\frac{c_3 c_6}{\xi^q}\}$.
    We apply \eqref{L1esti} to \eqref{dt:vpwp-2} and put $y(t):= \io (v^q(\cdot,t)+ w^q(\cdot,t))$ for $t\in[0,\tmax)$ to obtain 
    \[
    y'(t) \le -q\mu_w y(t) + c_8 \lp{1}{v_0+\xi w_0}^q e^{-q\cgam t}
    \quad\mbox{for all $t\in(0,T)$,}
    \]
    where $c_8:=c_7e^{q(\rho_v+\cgam)T_0}$.
    Solving this differential inequality and using the relation $\cgam<\mu_w$ in \eqref{constants} yields 
    \begin{align*}
    y(t) 
    &\le e^{-q\mu_w t}y(0) + \frac{c_8\lp{1}{v_0+\xi w_0}^q}{q(\mu_w-\cgam)}(e^{-q\cgam t}-e^{-q\mu_w t})
    \\
    &\le \left( y(0) + \frac{c_8}{q(\mu_w-\cgam)} \lp{1}{v_0+\xi w_0}^q\right)e^{-q\cgam t}
    \quad\mbox{for all $t\in[0,T)$,}
    \end{align*}
    which leads to the conclusion of this lemma.
\end{proof}

We next prove a decay estimate for $\nabla v$ on $[0,T)$.

\begin{lem}\label{Lpesti:nablav}
    Let $\xi,\cdel,\cgam>0$ satisfy \eqref{constants}. Moreover, assume that $\lp{q}{\nabla v_0}\le1$. Then there exists $C>0$ such that
    \[
        \lp{q}{\nabla v(\cdot,t)} 
        \le \Kth \lp{q}{\nabla v_0} e^{-\lambda D_v t}
        +C \left( \lp{q}{v_0}+\lp{q}{w_0}\right) e^{-\cgam t}
    \]
    for all $t\in[0,T)$.
\end{lem}
\begin{proof}
    The definition of $T$ in \eqref{T} and the assumption $\lp{q}{\nabla v_0}\le1$ ensure that 
    \[
    \lp{\infty}{\rho_v-\gamma_v u}
    \le \rho_v+\gamma_v \left(\alpha+L+1+\frac{\beta_u}{\delta_u}\right)=:c_1
    \quad\mbox{on $[0,T)$.}
    \]
    Using this estimate and the second equation in \eqref{P} as well as Lemma \ref{semi}, we obtain
    \begin{align*}
    \lp{q}{\nabla v(\cdot,t)}
    &\le \lp{q}{\nabla e^{tD_v\Delta}v_0} 
         + \int^t_0 \lp{q}{\nabla e^{(t-s)D_v\Delta}[(\rho_v-\gamma_v u)v+\mu_v w]}\,ds
    \\
    &\le \Kth e^{-\lambda D_v t} \lp{q}{\nabla v_0}
    \\&\quad\,
         + \Ktw \int^t_0 (1+[D_v(t-s)]^{-\frac12})e^{-\lambda D_v(t-s)}(c_1\lp{q}{v}+\mu_v \lp{q}{w})\,ds
    \end{align*}
    for all $t\in[0,T)$, which together with Lemma \ref{Lpesti:vw} implies
    \begin{align*}
    \lp{q}{\nabla v(\cdot,t)}
    &\le \Kth e^{-\lambda D_v t} \lp{q}{\nabla v_0}
    \\&\quad\,
         + c_2 \left( \lp{q}{v_0}^q + \lp{q}{w_0}^q + \lp{1}{v_0+\xi w_0}^q \right)^\frac1q 
    \\&\quad\,\quad\,
         \times\int^t_0 (1+[D_v(t-s)]^{-\frac12})e^{-\lambda D_v(t-s)}e^{-\cgam s}\,ds
    \end{align*}
    for all $t\in[0,T)$ with some $c_2>0$.
    Here, we see that for all $t\in[0,T)$,
    \[
    \int^t_0 (1+[D_v(t-s)]^{-\frac12})e^{-\lambda D_v(t-s)}e^{-\cgam s}\,ds
    \le e^{-\cgam t}\int^\infty_0 (1+[D_v \tilde{s}]^{-\frac12})e^{-(\lambda D_v-\cgam)\tilde{s}}\,d\tilde{s}
    \]
    and $\int^\infty_0 (1+[D_v \tilde{s}]^{-\frac12})e^{-(\lambda D-\cgam)\tilde{s}}\,d\tilde{s}<\infty$ because $\cgam<\lambda D_v$ by \eqref{constants}. 
    Thus we can arrive at the conclusion.
\end{proof}

Lemmas \ref{L1decay}--\ref{Lpesti:nablav} 
enable us to prove a decay estimate for $u-\beta_u/\delta_u$. 

\begin{lem}\label{lem:u-b/d}
    Let $\xi,\cdel,\cgam>0$ satisfy \eqref{constants}. 
    Moreover, assume that $\lp{q}{\nabla v_0}\le1$. Then there exists $C>0$ such that
    \begin{align*}
        &\left\|u(\cdot,t)-\frac{\beta_u}{\delta_u}\right\|_{L^\infty(\Omega)}
        \\
        &\le \alpha e^{-\delta_u t} + L \lp{q}{\nabla v_0}e^{- \cgam t} 
        + C \left( \lp{q}{\nabla v_0}^2 + \lp{q}{v_0} + \lp{q}{w_0} \right) e^{-\cgam t}
    \end{align*}
    for all $t\in[0,T)$, where 
    \[
    L=\chi_u\Kth\Kf \left(\alpha + 1 + \frac{\beta_u}{\delta_u}\right) \int^\infty_0 (1+[D_u \tilde{s}]^{-\frac12-\frac{n}{2q}})e^{- (\lambda D_u + \delta_u - \cgam)\tilde{s}}\,d\tilde{s}<\infty.
    \]
\end{lem}
\begin{proof}
    We observe from the first equation in \eqref{P} and Lemma \ref{semi} that
    \begin{align*}
        \left\|u-\frac{\beta_u}{\delta_u}\right\|_{L^\infty(\Omega)}
        &\le \left\|e^{t(D_u\Delta - \delta_u)} \left(u_0-\frac{\beta_u}{\delta_u}\right)\right\|_{L^\infty(\Omega)}
        \\&\quad\,
        + \int^t_0 \left\| e^{(t-s)(D_u \Delta - \delta_u)}[-\chi_u \nabla \cdot (u\nabla v)-\gamma_u uv] \right\|_{L^\infty(\Omega)}\,ds
        \\
        &\le e^{-\delta_u t}\left\|u_0-\frac{\beta_u}{\delta_u}\right\|_{L^\infty(\Omega)}
        \\&\quad\,
        + \Kf \int^t_0 ( 1+[D_u (t-s)]^{-\frac12 - \frac{n}{2q}} )e^{-(\lambda D_u + \delta_u)(t-s)} \chi_u \lp{q}{u\nabla v}\,ds
        \\&\quad\,
        + \Ko \int^t_0 ( 1+[D_u (t-s)]^{- \frac{n}{2q}} )e^{-(\lambda D_u + \delta_u)(t-s)} \gamma_u \lp{q}{uv}\,ds
    \end{align*}
    for all $t\in[0,T)$. By virtue of \eqref{T} we have
    \[
    \lp{\infty}{u} \le \alpha + 1 + L\lp{q}{\nabla v_0} + \frac{\beta_u}{\delta_u} 
    \quad\mbox{on $[0,T)$.}
    \]
    This together with Lemmas \ref{Lpesti:nablav} and \ref{Lpesti:vw} as well as the assumption $\lp{q}{\nabla v_0}\le1$ provides
    \begin{align*}
    \lp{q}{u(\cdot,s)\nabla v(\cdot,s)} 
    &\le \left(\alpha + 1 + L\lp{q}{\nabla v_0} + \frac{\beta_u}{\delta_u}\right) \Kth \lp{q}{\nabla v_0} e^{-\lambda D_v s}
    \\&\quad\,
        +c_1\left( \lp{q}{v_0} + \lp{q}{w_0} \right) e^{-\cgam s}
    \\
    &= \left(\alpha + 1 + \frac{\beta_u}{\delta_u}\right) \Kth \lp{q}{\nabla v_0} e^{-\lambda D_v s}
    + \Kth L \lp{q}{\nabla v_0}^2 e^{-\lambda D_v s}
    \\&\quad\,
        +c_1\left( \lp{q}{v_0} + \lp{q}{w_0} \right) e^{-\cgam s}
    \end{align*}
    and 
    \begin{align*}
    \lp{q}{u(\cdot,s) v(\cdot,s)} 
    &\le c_2 \left( \lp{q}{v_0} + \lp{q}{w_0} \right) e^{-\cgam s}
    \end{align*}
    with some $c_1,c_2>0$. 
    Moreover, since $q>n$ and $\cgam<\min\{\lambda D_u + \delta_u, \lambda D_v\}$ by \eqref{constants}, we see that 
    \begin{align*}
    \int^t_0 ( 1+[D_u (t-s)]^{-\frac12 - \frac{n}{2q}} )e^{-(\lambda D_u + \delta_u)(t-s)}e^{-\lambda D_v s} \,ds
    \le c_3 e^{-\cgam t},
    \\
    \int^t_0 ( 1+[D_u (t-s)]^{-\frac12 - \frac{n}{2q}} )e^{-(\lambda D_u + \delta_u)(t-s)}e^{-\cgam s} \,ds
    \le c_3 e^{-\cgam t}
    \end{align*}
    and 
    \[
    \int^t_0 ( 1+[D_u (t-s)]^{- \frac{n}{2q}} )e^{-(\lambda D_u + \delta_u)(t-s)}e^{-\cgam s} \,ds
    \le c_4 e^{-\cgam t},
    \]
    where 
    $c_3:=\int^\infty_0 (1+[D_u \tilde{s}]^{-\frac12-\frac{n}{2q}})e^{- (\lambda D_u + \delta_u - \cgam)\tilde{s}}\,d\tilde{s}$,
    $c_4:=\int^\infty_0 (1+[D_u \tilde{s}]^{-\frac{n}{2q}})e^{- (\lambda D_u + \delta_u - \cgam)\tilde{s}}\,d\tilde{s}$ are finite.
    Hence we can find $c_5>0$ such that 
    \begin{align*}
        \left\|u-\frac{\beta_u}{\delta_u}\right\|_{L^\infty(\Omega)}
        &\le \left\|u_0-\frac{\beta_u}{\delta_u}\right\|_{L^\infty(\Omega)}e^{-\delta_u t}
        + c_3\chi_u\Kth\Kf\left(\alpha + 1 + \frac{\beta_u}{\delta_u}\right) \lp{q}{\nabla v_0} e^{- \cgam t}
        \\&\quad\,
        + c_5\left( \lp{q}{\nabla v_0}^2 + \lp{q}{v_0} + \lp{q}{w_0} \right) e^{-\cgam t}
    \end{align*}
    for all $t\in[0,T)$, which implies the conclusion.
\end{proof}

Now we shall show $T=\tmax$ via Lemma \ref{lem:u-b/d}.

\begin{lem}\label{lem:decay:uvw}
    Let $\xi,\cdel,\cgam>0$ satisfy \eqref{constants}.
    Then, one can find $\ep_0\in(0,1]$ with the following property\/{\rm :} 
    Let $\ep \in (0,\ep_0]$. If $(u_0,v_0,w_0,z_0)$ fulfills \eqref{condi;n=2;initial} and 
    \begin{align}\label{smallness}
    \lp{q}{v_0} + \lp{q}{w_0} \le \ep
    \quad\mbox{and}\quad
    \lp{q}{\nabla v_0} \le \sqrt{\ep},
    \end{align}
    then $T=\tmax$ and  
    \[
        \left\|u(\cdot,t)-\frac{\beta_u}{\delta_u}\right\|_{L^\infty(\Omega)}
        \le \alpha e^{-\delta_u t} + L \lp{q}{\nabla v_0}e^{- \cgam t} 
        + e^{-\cgam t}
    \]
    for all $t\in[0,\tmax)$. 
    Moreover, there exists $C>0$ such that
    \[
    \| v(\cdot,t) \|_{W^{1,q}(\Omega)}
    \le C \left( \lp{q}{\nabla v_0} + \lp{q}{v_0} + \lp{q}{w_0} \right) e^{-\cgam t}
    \]
    and
    \[
    \lp{q}{w(\cdot,t)}
    \le C \left( \lp{q}{v_0} + \lp{q}{w_0} \right) e^{-\cgam t}
    \]
    for all $t\in[0,\tmax)$.
\end{lem}
\begin{proof}
    We put $\ep_0 = \min\{1,\frac{1}{4C}\}$, where $C>0$ is given by Lemma \ref{lem:u-b/d}, 
    and take $\ep \le \ep_0$.
    Thanks to Lemma \ref{lem:u-b/d} and \eqref{smallness} we can obtain
    \begin{align*}
    \left\|u(\cdot,t)-\frac{\beta_u}{\delta_u}\right\|_{L^\infty(\Omega)}
    &\le \alpha e^{-\delta_u t} + L \lp{q}{\nabla v_0}e^{- \cgam t} + 2C\ep e^{-\cgam t}
    \\
    &\le \alpha e^{-\delta_u t} + L \lp{q}{\nabla v_0}e^{- \cgam t} + \frac{1}{2} e^{-\cgam t}
    \quad\mbox{for all $t\in[0,T)$,}
    \end{align*}
    which allows us to derive $T=\tmax$. 
    Indeed, if $T<\tmax$, then there exists $\tau_0>0$ small enough such that
    $\|u(\cdot,t)-\beta_u/\delta_u\|_{L^\infty(\Omega)}
    \le \alpha e^{-\delta_u t} + L \lp{q}{\nabla v_0}e^{- \cgam t} + e^{-\cgam t}$
    for all $t\in[0,T+\tau_0)$. This however contradicts the definition of $T$.
    In view of Lemmas \ref{Lpesti:vw}--\ref{lem:u-b/d} the proof is complete.
\end{proof}

Before proving Theorem \ref{thm;sta}, we derive an $L^\infty$ decay estimate for $w$, which ensures that $w$ is small if the initial data are small.

\begin{lem}\label{lem:decay:w}
    Let $\xi,\cdel,\cgam>0$ satisfy \eqref{constants}.
    Then, one can find $\ep_0\in(0,1]$ with the following property\/{\rm :} 
    Let $\ep \in (0,\ep_0]$. If $(u_0,v_0,w_0,z_0)$ fulfills \eqref{condi;n=2;initial} and \eqref{smallness}, 
    then there exists $C>0$ such that
    \[
        \lp{\infty}{w(\cdot,t)} 
        \le C \left( \lp{\infty}{w_0}+ \lp{q}{\nabla v_0} + \lp{q}{v_0} \right) e^{-\cgam t}
    \]
    for all $t\in[0,\tmax)$.
\end{lem}
\begin{proof}
    By virtue of Lemma \ref{lem:decay:uvw} and the Sobolev embedding 
    $W^{1,q}(\Omega) \hookrightarrow L^\infty(\Omega)$, 
    there exists $c_1>0$ such that
    \[
    \| v(\cdot,t) \|_{L^\infty(\Omega)}
    \le c_1 \left( \lp{q}{\nabla v_0} + \lp{q}{v_0} + \lp{q}{w_0} \right) e^{-\cgam t}
    \]
    and moreover, 
    $\lp{\infty}{u(\cdot,t)} \le \alpha + L + 1 + \beta_u/\delta_u$
    for all $t\in[0,\tmax)$.
    Therefore, from the third equation in \eqref{P} we have
    \begin{align*}
        w_t 
        \le D_w \Delta w - \mu_w w
        + c_2 \left( \lp{q}{\nabla v_0} + \lp{q}{v_0} + \lp{q}{w_0} \right) e^{-\cgam t} 
    \end{align*}
    for all $t\in[0,\tmax)$ with some $c_2>0$. 
    Noting from \eqref{constants} that $\cgam<\mu_w$ and using a comparison principle, we can arrive at the conclusion.
\end{proof}

\subsection{Proof of Theorem \ref{thm;sta}}

Thanks to Lemma \ref{lem:decay:w} we can establish a bound for $z$ in $L^p(\Omega)$ with $p>1$. 
Indeed, for arbitrary $b>0$, by choosing small initial data $v_0$ and $w_0$, 
we obtain the estimate 
    \[
        0\le w \le b \quad\mbox{on $\Omega \times [0,\tmax)$} 
    \]
from Lemma \ref{lem:decay:w}. 
This pointwise estimate enables us to use a testing argument similar to that in the proof of \cite[Lemma 4.2]{MT2}. Moreover, we apply the Gagliardo--Nirenberg inequality and the $L^1$ estimate in Lemma \ref{mass} to show the following lemma. Therefore we omit the proof here.

\begin{lem}\label{Lpbound:z}
    Let $\xi,\cdel,\cgam>0$ satisfy \eqref{constants} and $p>1$.
    Then, one can find $\ep_1\in(0,1]$ with the following property\/{\rm :} 
    Let $\ep \in (0,\ep_1]$. If $(u_0,v_0,w_0,z_0)$ fulfills \eqref{condi;n=2;initial} and \eqref{smallness} as well as
    \begin{align}\label{smallness:w_0}
    \lp{\infty}{w_0} \le \ep,
    \end{align}
    then there exists $C>0$ such that
    \[
    \lp{p}{z(\cdot,t)} \le C
    \quad\mbox{for all $t\in[0,\tmax)$.}
    \]
\end{lem}

As in \cite[Lemmas 4.4 and 4.5]{MT2},
a combination of semigroup estimates (Lemma \ref{semi}) and Lemmas \ref{lem:decay:uvw}--\ref{Lpbound:z} leads to the following decay estimates for $\nabla w$ and $z$.

\begin{lem}\label{lem:decay:nabwz}
    Let $\xi,\cdel,\cgam>0$ satisfy \eqref{constants}.
    Then, one can find $\ep_1\in(0,1]$ with the following property\/{\rm :} 
    Let $\ep \in (0,\ep_1]$. If $(u_0,v_0,w_0,z_0)$ fulfills \eqref{condi;n=2;initial} and \eqref{smallness} as well as \eqref{smallness:w_0},
    then there exists $C>0$ such that
    \[
    \lp{q}{\nabla w(\cdot,t)} \le Ce^{-\cgam t}
    \quad\mbox{and}\quad
    \lp{\infty}{z(\cdot,t)} \le Ce^{-\cgam t}
    \quad\mbox{for all $t\in[0,\tmax)$.}
    \]
\end{lem}

\begin{proof}[Proof of Theorem \ref{thm;sta}]
    By virtue of Lemmas \ref{lem:decay:uvw} and \ref{lem:decay:nabwz} as well as \eqref{criterion1} we see that $\tmax=\infty$. 
    Recalling Lemmas \ref{lem:decay:uvw}--\ref{lem:decay:nabwz}
    leads to the conclusion of Theorem \ref{thm;sta}.
\end{proof}
%
%
\section{Instability of the infection-free equilibrium}\label{sec:insta}
In this section we will show additional properties of global solutions to \eqref{P}, which are obtained in \cite{FLM3}, to establish instability of the infection-free equilibrium $(\beta_u/\delta_u,0,0,0)$. 
We first obtain a priori estimates for generalized settings (Section \ref{Sec;Preli}), and then show an estimate for $\io v$ in 2-dimensional setting (Section \ref{2Dsetting}) and in 3-dimensinal setting (Section \ref{3Dsetting}). 

\subsection{A priori estimates}\label{Sec;Preli}

In this section we collect a priori estimates 
for solutions to the following problem:
  \begin{align}\label{AP}
  \begin{cases}
    u_t = D_u \Delta u - \chi_u \nabla \cdot (u\sigma'(u) \nabla v) 
            - \gamma_u \sigma(u)v - \delta_u u + \beta_u,
    &x \in \Omega,\ t>0, \\
    v_t = D_v \Delta v + \rho_v v -\gamma_v \sigma(u) v + \mu_v w,
    &x \in \Omega,\ t>0, \\
    w_t = D_w \Delta w + \gamma_w \sigma(u) v - \alpha_w w\sigma(z) - \mu_w w,
    &x \in \Omega,\ t>0, \\
    z_t = D_z \Delta z - \chi_z \nabla \cdot (z \sigma'(z) \nabla w)
            + \alpha_z f(w) \sigma(z) - \delta_z z,
    &x \in \Omega,\ t>0, \\
    \nabla u \cdot \nu 
    = \nabla v \cdot \nu 
    = \nabla w \cdot \nu
    = \nabla z \cdot \nu
    = 0,
    &x \in \partial \Omega,\ t>0, \\
    u(\cdot,0) = u_0, 
    \quad
    v(\cdot,0) = v_0, 
    \quad
    w(\cdot,0) = w_0,
    \quad
    z(\cdot,0) = z_0,
    &x \in \Omega, 
  \end{cases}
  \end{align}
where $(u_0.v_0,w_0,z_0)\in C^0(\ol{\Omega})\times W^{1,q}(\Omega) \times W^{1,q}(\Omega)\times C^0(\ol{\Omega})$ for some $q>n$ is nonnegative and such that $\log{v_0} \in L^1(\Omega)$ and
\begin{align}\label{condi;initial}
  \io u_0 \log u_0 + \lp{\infty}{v_0} + \lp{\infty}{w_0} + \io z_0 \log z_0 \le A  
\end{align}
for some $A>0$, and 
\begin{align}
  \sigma\in \Sigma:= 
  \left\{ 
    \tilde{\sigma}\in C^{\infty} ([0,\infty)) 
  \;\Big\vert\;
    \tilde{\sigma}(0) = 0, 0\le \tilde{\sigma}'(s) \le 1, 
    \frac{s \tilde{\sigma}'(s)}{\tilde{\sigma}(s)}\le 2 \ \mbox{for every}\ s>0
  \right\}. 
\end{align}

We first recall the local existence of solutions to \eqref{AP}. 

\begin{lem}\label{local}
Let $\Omega \subset \mathbb{R}^n$ $(n\ge2)$ 
be a smooth, bounded domain and assume \eqref{condi;constants}. 
Suppose that \eqref{f} is satisfied and that 
\[
  (u_0,v_0,w_0,z_0) \in 
    C^0(\ol{\Omega}) \times W^{1,q}(\Omega) \times W^{1,q}(\Omega) \times C^0(\ol{\Omega}) 
    \quad\mbox{is nonnegative}
\]
for some $q>n$, 
as well as $\sigma\in \Sigma$.  
Then there exist $\tmax \in(0,\infty]$ and a uniquely determined solution
  \[
    (u,v,w,z)\in C^0([0,\tmax);C^0(\ol{\Omega}) \times W^{1,q}(\Omega) \times W^{1,q}(\Omega) \times C^0(\ol{\Omega}))
    \cap \big( C^{2,1}(\ol{\Omega}\times(0,\tmax)) \big)^4
  \]
of \eqref{AP} which is nonnegative and has the property that 
  \[
    \mbox{if $\tmax<\infty$}, \quad\mbox{then}\quad
    \limsup_{t\nearrow\tmax}\left( \|u(\cdot,t)\|_{L^\infty(\Omega)} + \|z(\cdot,t)\|_{L^\infty(\Omega)} \right) = \infty.
  \]
\end{lem}

We then collect several a priori estimates for the solutions. 

\begin{lem}\label{Lem;Esti;L1ofu}
We have 
 \[
   \io u(\cdot,t) 
   \le \frac{\beta_u}{\delta_u}|\Omega| 
   + e^{-\delta_u t} \left(\io u_0- \frac{\beta_u}{\delta_u}|\Omega|\right) 
 \]
 for all $t \in (0,\tmax)$ and all $\sigma \in \Sigma$. 
\end{lem}
\begin{proof}
Noticing from nonnegativity of $u$ and the fact $\sigma'(s)\ge 0$ for all $s>0$ that $\sigma(u) \ge 0$,  
from integrating the first equation in \eqref{AP} over $\Omega$, we obtain 
 \[
  \frac d{dt} \io u 
  = -\gamma_u \io \sigma(u)v - \delta_u \io u + \beta_u |\Omega|
  \le - \delta_u \io u + \beta_u |\Omega|, 
 \]
  which implies the conclusion.
\end{proof}

\begin{lem}\label{Lem;Esti;LogV}
We have
\[
  \io \log v(\cdot,t) 
  \ge 
  \left( \rho_v -\frac{\beta_u}{\delta_u} \gamma_v \right)|\Omega|t 
  - \frac{\gamma_v}{\delta_u} (1-e^{-\delta_u t})
  \left( \io u_0- \frac{\beta_u}{\delta_u}|\Omega| \right) 
  + \io \log v_0
 \]
 for all $t \in (0,\tmax)$ and all $\sigma \in \Sigma$. 
\end{lem}
\begin{proof}
From the second equation in \eqref{AP} we have 
\begin{align}\label{esti;difLogV}
  \frac d{dt} \io \log v 
  = 
  D_v \io \frac{|\nabla v|^2}{v^2} 
  + \rho_v|\Omega| - \gamma_v \io \sigma(u) 
  + \mu_v \io \frac wv. 
\end{align}
Here, noting the facts that $0\le \sigma'(s) \le 1$ and that $\sigma(0) =0$, we see that 
$\sigma(u) = \int_0^u \sigma'(s) \, ds \le u$, 
which together with Lemma \ref{Lem;Esti;L1ofu} means that 
\[
 \io \sigma(u) 
 \le 
   \io u 
 \le 
   \frac{\beta_u}{\delta_u}|\Omega| 
   + e^{-\delta_u t} 
     \left(\io u_0- \frac{\beta_u}{\delta_u}|\Omega|\right).  
\]
Thus a combination of this estimate and \eqref{esti;difLogV} 
implies that 
\[
  \frac d{dt} \io \log v 
  \ge  
  \left(\rho_v - \frac{\beta_u}{\delta_u}\gamma_v \right) |\Omega| 
  - \gamma_v e^{-\delta_u t} 
    \left(\io u_0- \frac{\beta_u}{\delta_u}|\Omega|\right).   
\]
Integrating this over $(0,t)$, we obtain this lemma. 
\end{proof}

\begin{lem}\label{Lem;Esti;L1V}
We have
\[
  \frac{1}{|\Omega|}\io v(\cdot,t) 
  \ge 
  C(u_0,v_0)
  e^{\left( \rho_v -\frac{\beta_u}{\delta_u} \gamma_v \right)t }
\]
for all $t \in (0,\tmax)$ and all $\sigma \in \Sigma$, where 
\[
  C(u_0,v_0):= \exp\left\{  
    - \frac{\gamma_v}{\delta_u|\Omega|}
      \left| \io u_0- \frac{\beta_u}{\delta_u}|\Omega| \right| 
    + \frac{1}{|\Omega|} \io \log v_0 
  \right\}. 
\] 
\end{lem}
\begin{proof}
From Lemma \ref{Lem;Esti;LogV} and the fact $0\le 1-e^{-\delta_u t}\le 1$ (for all $t>0$) we obtain 
\[
  \io \log v(\cdot,t) 
  \ge 
  \left( \rho_v -\frac{\beta_u}{\delta_u} \gamma_v \right)|\Omega|t 
  - \frac{\gamma_v}{\delta_u} 
    \left| \io u_0- \frac{\beta_u}{\delta_u}|\Omega| \right| 
  + \io \log v_0, 
\]
which together with the Jensen inequality enables us to obtain the estimate 
\begin{align*}
  \log\left( \frac{1}{|\Omega|}\io v \right) 
  &\ge
  \frac{1}{|\Omega|} \io \log v 
\\
  &\ge 
  \left( \rho_v -\frac{\beta_u}{\delta_u} \gamma_v \right)t 
  - \frac{\gamma_v}{\delta_u|\Omega|} 
    \left| \io u_0- \frac{\beta_u}{\delta_u}|\Omega| \right| 
  + \frac{1}{|\Omega|} \io \log v_0. 
\end{align*}
Therefore, we have 
\[
  \frac{1}{|\Omega|}\io v(\cdot,t) \ge C(u_0,v_0)e^{\left( \rho_v -\frac{\beta_u}{\delta_u} \gamma_v \right)t }, 
\]
where 
\[
  C(u_0,v_0):= \exp\left\{  
    - \frac{\gamma_v}{\delta_u|\Omega|}
      \left| \io u_0- \frac{\beta_u}{\delta_u}|\Omega| \right| 
    + \frac{1}{|\Omega|} \io \log v_0 
  \right\}. 
\]
This concludes the proof. 
\end{proof}

\subsection{2D setting}\label{2Dsetting}

\begin{proof}[Proof of Theorem \ref{thm;insta;n=2}] 
In the case that $n=2$ we consider \eqref{AP} 
with $\sigma = \mbox{id}$, that is, \eqref{P}.
Let $(u_0,v_0,w_0,z_0)$ satisfy \eqref{condi;n=2;initial} 
and $\log{v_0} \in L^1(\Omega)$.
Thanks to \cite[Theorem 1.1]{FLM3} 
we have a unique global classical solution to \eqref{P}, 
and thus Lemma \ref{Lem;Esti;L1V} implies that 
\[
  \frac{1}{|\Omega|}\io v(\cdot,t) 
  \ge 
  C(u_0,v_0)
  e^{\left( \rho_v -\frac{\beta_u}{\delta_u} \gamma_v \right)t }
  \quad\mbox{for all $t\in(0,\infty)$,}
\]
which derives this theorem.
\end{proof}

\subsection{3D setting}\label{3Dsetting}
In the case that $n=3$ we will consider an approximate problem of \eqref{P}. 
We first fix $\zeta\in C^\infty(\mathbb{R};[0,1])$ satisfying $\zeta(s) = 1$ for $s\le 1$ and $\zeta(s)=0$ for $s\ge 2$, and then put 
\[
  \sigma_\ep (s) := \int_0^s \zeta(\ep\tau)\, d\tau, \quad s\ge 0
\]
for all $\ep\in (0,1)$. 
Now we note that $\sigma_\ep\in \Sigma$ (see \cite[(5.1)]{FLM3}) and 
for each $s\ge 0$, $\sigma_\ep(s) \to s$ and $\sigma_\ep'(s) \to 1$ as $\ep \to 0$. 
Moreover, we take $(u_0,v_0,w_0,z_0)$ satisfying \eqref{condi;n=3;initial;1} and \eqref{condi;n=3;initial;2}, 
and find nonnegative functions 
$(u_{0\ep}),(v_{0\ep}),(w_{0\ep}),(z_{0\ep})\subset C^\infty(\ol{\Omega})$ satisfying \eqref{condi;initial} with some $\ep$-independent $A>0$ and 
\begin{align}\label{condi;ini;appro1}
  (u_{0\ep},z_{0\ep}) &\to (u_0,z_0)
  && \mbox{in}\ (L^1(\Omega))^2,
\\ \notag
  (\sqrt{v_{0\ep}},\sqrt{w_{0\ep}}) &\to (\sqrt{v_0},\sqrt{w_0})
  && \mbox{in}\ (W^{1,2}(\Omega))^2,
  \\ \label{condi;ini;appro2}
  \log v_{0\ep} &\to \log v_0 
  &&\mbox{in} \ L^1(\Omega)
\end{align}
as $\ep \searrow 0$. 

In this section we consider \eqref{AP} with $\sigma=\sigma_\ep$ and $(u_0,v_0,w_0,z_0) = (u_{0\ep},v_{0\ep},w_{0\ep},z_{0\ep})$ (we again call this problem \eqref{AP}).  
Now, from Lemma local, for all $\ep \in (0,1)$ there exist 
the maximal existence time $T_{{\rm max}, \ep} \in (0,\infty]$ and the classical solution $(u_\ep, v_\ep,w_\ep,z_\ep)$ of \eqref{AP} on $(0,T_{{\rm max}, \ep}) $. 
Here, we have already known some properties of the approximate solutions $(u_\ep, v_\ep,w_\ep,z_\ep)$ in \cite{FLM3}; we first recall several properties which will be used later.

\begin{lem}[{\cite[Lemma 5.1]{FLM3}}]\label{Lem;n=3;GEofAP}
Assume that $n=3$. Then $T_{{\rm max}, \ep} = \infty$ holds. 
\end{lem}

\begin{lem}\label{Lem;n=3;convergence}
Assume that $n=3$. Then there is a quadruple of functions $(u,v,w,z)$ satisfying the following\/{\rm :} 
\begin{enumerate}
  \item $(u_\ep, v_\ep,w_\ep,z_\ep)\to (u,v,w,z)$ in $(L^1_{\rm loc}(\ol{\Omega}\times [0,\infty)))^4$ and a.e.\ in $\Omega \times (0,\infty)$ 
  as $\ep \searrow0$. 
  \item $(u,v,w,z)$ is a weak solution of \eqref{P} in the sense of \! {\rm \cite[Definition 5.5]{FLM3}}. 
  \item $v\in L^\infty_{\rm loc}([0,\infty),L^\infty(\Omega))$. 
\end{enumerate}
\end{lem}
\begin{proof}
The first and second results are obtained in \cite[Lemmas 5.4 and 5.6]{FLM3}. 
Moreover, in light of \cite[Lemma 3.3]{FLM3}, we see that for all $T>0$ there exists $C_1>0$ such that 
\[
  \sup_{t\in (0,T)}\lp{\infty}{v_\ep (\cdot,t)} \le C_1 
\]
for all $\ep >0$. This together with the first result entails $v\in L^\infty_{\rm loc}([0,\infty),L^\infty(\Omega))$. 
\end{proof}

By using these properties and a priori estimates in Section \ref{Sec;Preli} we shall show a lower estimate for $\io v$. 

\begin{lem}\label{Lem;Estimate;3d}
 There exists $C>0$ such that 
\[
 \io v(\cdot,t)
 \ge C e^{\left( \rho_v -\frac{\beta_u}{\delta_u} \gamma_v \right)t } 
 \]
for a.a.\ $t>0$. 
\end{lem}
\begin{proof}
Lemma \ref{Lem;Esti;L1V} entails that
\[
  \frac{1}{|\Omega|}\io v_\ep (\cdot,t) 
  \ge 
  C(u_{0\ep},v_{0\ep})
  e^{\left( \rho_v -\frac{\beta_u}{\delta_u} \gamma_v \right)t }, 
\]
holds for all $t \in (0,\tmax)$, where 
\[
  C(u_{0\ep},v_{0\ep}):= \exp\left\{  
    - \frac{\gamma_v}{\delta_u|\Omega|}
      \left| \io u_{0\ep}- \frac{\beta_u}{\delta_u}|\Omega| \right| 
    + \frac{1}{|\Omega|} \io \log v_{0\ep} 
  \right\}. 
\]   
Now, from Lemma \ref{Lem;n=3;convergence} we note that  
\[
  \int v_\ep (\cdot,t) \to \int v (\cdot,t) \quad \mbox{for a.a.}\  t>0 
\]
as $\ep \searrow 0$, 
and moreover, from \eqref{condi;ini;appro1} and \eqref{condi;ini;appro2} we see that 
\[
  C(u_{0\ep},v_{0\ep}) \to C(u_0,v_0) 
\] 
as $\ep \searrow 0$. 
This 
means that  
\[
  C(u_0,v_0)
  e^{\left( \rho_v -\frac{\beta_u}{\delta_u} \gamma_v \right)t }
  \le \frac{1}{|\Omega|}\io v(\cdot,t) 
\]
holds for a.a.\ $t >0$. 
\end{proof}

\begin{proof}[Proof of Theorem \ref{thm;insta;n=3}] 
Lemma \ref{Lem;Estimate;3d} together with the regularity 
$v\in L^\infty_{\rm loc}([0,\infty);L^\infty(\Omega))$ 
entails that Theorem \ref{thm;insta;n=3} holds. 
\end{proof}

\section*{Declaration of competing interest}

The authors declare that they have no known competing financial interests or personal relationships that could have appeared
to influence the work reported in this paper.

\section*{Declaration of generative AI use}
The results of this article and their proofs were established by the authors without any use of generative AI.
In the final stage of preparing this manuscript, the authors used Claude Opus 5.6 to find language mistakes and check computations. After using this tool, the authors reviewed and edited the content as needed and take full responsibility for the content of the published article.

\section*{Acknowledgment}
The authors M.M. and Y.T. are partially supported by JSPS KAKENHI Grant Number JP25K17265 and JP24K22844, respectively. 

\bibliographystyle{plain}
\bibliography{main.bbl}

\begin{thebibliography}{10}

\bibitem{Arumugam-Tyagi}
G.~Arumugam and J.~Tyagi.
\newblock {K}eller--{S}egel chemotaxis models: a review.
\newblock {\em Acta Appl.\ Math.}, 171:Paper No. 6, 82, 2021.

\bibitem{B-B-T-W}
N.~Bellomo, A.~Bellouquid, Y.~Tao, and M.~Winkler.
\newblock Toward a mathematical theory of {K}eller--{S}egel models of pattern
  formation in biological tissues.
\newblock {\em Math.\ Models Methods Appl.\ Sci.}, 25(9):1663--1763, 2015.

\bibitem{CL_2016}
X.~Cao and J.~Lankeit.
\newblock Global classical small-data solutions for a three-dimensional
  chemotaxis {N}avier--{S}tokes system involving matrix-valued sensitivities.
\newblock {\em Calc.\ Var.\ Partial Differential Equations}, 55(4):Art. 107,
  39, 2016.

\bibitem{Feng2024}
P.~Feng.
\newblock A spatial model to understand tuberculosis granuloma formation and
  its impact on disease progression.
\newblock {\em J. Nonlinear Complex Data Sci.}, 25(1):19--35, 2024.

\bibitem{FLM3}
M.~Fuest, J.~Lankeit, and M.~Mizukami.
\newblock Global solvability of a model for tuberculosis granuloma formation.
\newblock {\em Nonlinear Anal.\ Real World Appl.}, 85:Paper No. 104369, 2025.

\bibitem{KS1}
E.~F. Keller and L.~A. Segel.
\newblock Initiation of slime mold aggregation viewed as an instability.
\newblock {\em J. Theoret. Biol.}, 26(3):399--415, 1970.

\bibitem{KS2}
E.~F. Keller and L.~A. Segel.
\newblock Traveling bands of chemotactic bacteria: A theoretical analysis.
\newblock {\em J. Theoret. Biol.}, 30(2):235--248, 1971.

\bibitem{LW_Survey}
J.~Lankeit and M.~Winkler.
\newblock Facing low regularity in chemotaxis systems.
\newblock {\em Jahresber.\ Dtsch.\ Math.-Ver.}, 122(1):35--64, 2020.

\bibitem{MT2}
M.~Mizukami and Y.~Tanaka.
\newblock Boundedness and asymptotic stability in a model for tuberculosis
  granuloma formation.
\newblock {\em Z. Angew. Math. Phys.}, 77(4):Paper No. 111, 16, 2026.

\bibitem{W_2010}
M.~Winkler.
\newblock Aggregation vs.\ global diffusive behavior in the higher-dimensional
  {K}eller--{S}egel model.
\newblock {\em J. Differential Equations}, 248(12):2889--2905, 2010.

\bibitem{ZZ_2026_ZAMP}
T.~Zhou and P.~Zheng.
\newblock Global existence of classical solutions in a flux-limited chemotaxis
  model for tuberculosis granuloma formation.
\newblock {\em Z. Angew. Math. Phys.}, 77(8):Paper No. 236, 16, 2026.

\end{thebibliography}
\end{document}